\documentclass[12pt]{article}
\usepackage[top=0.92in,bottom=0.92in,left=1in,right=1in]{geometry}
\usepackage[T1]{fontenc}
\usepackage{lmodern,microtype}
\usepackage{amsmath,amsthm,amssymb,mathtools}
\usepackage{enumitem,array,booktabs,longtable}
\usepackage{needspace}
\setlist[enumerate]{topsep=3pt,itemsep=2pt,parsep=0pt,partopsep=0pt}
\usepackage{hyperref}
\hypersetup{colorlinks=true,linkcolor=blue,citecolor=blue,urlcolor=blue,
 pdftitle={Four Weighted Squares of Integral Matrices},
 pdfauthor={Hongjian Li and Weilin Zhang}}
\allowdisplaybreaks
\numberwithin{equation}{section}
\newtheorem{theorem}{Theorem}[section]
\newtheorem{lemma}[theorem]{Lemma}
\newtheorem{proposition}[theorem]{Proposition}
\newtheorem{corollary}[theorem]{Corollary}
\theoremstyle{definition}

\theoremstyle{remark}
\newtheorem{remark}[theorem]{Remark}
\newcommand{\F}{\mathbb F}
\newcommand{\Z}{\mathbb Z}
\newcommand{\Q}{\mathbb Q}
\newcommand{\Fp}{\F_p}
\newcommand{\tr}{\operatorname{tr}}
\newcommand{\rank}{\operatorname{rank}}
\newcommand{\GL}{\operatorname{GL}}
\newcommand{\SL}{\operatorname{SL}}
\newcommand{\diag}{\operatorname{diag}}
\newcommand{\im}{\operatorname{im}}
\newcommand{\cL}{\mathcal L}
\newcommand{\trans}{\mathsf T}

\begin{document}
\title{Four Weighted Squares of Integral Matrices}
\author{
Hongjian Li$^{1,}$\footnote{E-mail: lhj@gdufs.edu.cn. Supported by the Youth Fund Project for Humanities and Social Sciences Research of the Ministry of Education of China, entitled "Research on the Decidability of Matrix Diophantine Equations to Expand the Pool of Candidate Hard Problems for Post-Quantum Cryptography" (Grant No. 26YJCAQ005), and by the Projects of Guangdong University of Foreign Studies (Grant Nos. 2026XJJG050 and 2024RC063).}\quad
Weilin Zhang$^{2,}$\footnote{Corresponding author. E-mail: weilin@gzhu.edu.cn.}\\
{\small\it $^{1}$School of Mathematics and Statistics, Guangdong University of Foreign Studies,}\\
{\small\it Guangzhou 510006, Guangdong, P. R. China}\\
{\small\it $^{2}$School of Mathematics and Information Science, Guangzhou University,}\\
{\small\it Guangzhou 510006, Guangdong, P. R. China}
}
\date{}
\maketitle

\noindent\textbf{Abstract.}\quad
For $n\ge2$, let $f(n)$ be the least positive integer $m$ such that
every diagonal form $\sum_{i=1}^m a_iX_i^2$ with pairwise coprime integer
coefficients represents every matrix in $M_n(\Z)$. We prove that $f(n)=4$
for all $n\ge2$. The target $I_n+2E_{11}$ gives the lower bound
in every order since it cannot be written as $X^2+Y^2+4Z^2$.
For the upper bound, we prescribe the lower-left block and the difference
of the two diagonal traces. The remaining equations form an integral
linear system whose image we determine by reduction modulo primes.
As a consequence, any three unit coefficients suffice over $\Z/m\Z$
for $m\ge2$ and over the $p$-adic integers for every prime $p$.
Three variables are necessary over $\Z_2$ and over $\Z/m\Z$ when $4\mid m$.



\section{Introduction}\label{sec:intro}

Vaserstein~\cite{Vaserstein1986} proved that every integral matrix of
order $n\ge2$ is a sum of three squares. What happens if we prescribe
the coefficients of the squares? For a commutative ring $R$ and
$a_1,\ldots,a_m\in R$, we call the diagonal form
\[
 Q_a(X_1,\ldots,X_m)=\sum_{i=1}^m a_iX_i^2
\]
\emph{universal on $M_n(R)$} if it represents every matrix in $M_n(R)$.
The variables are arbitrary matrices in $M_n(R)$ and need not commute.

Following Lee~\cite{Lee2018}, let $f(n)$ be the least positive integer
$m$ for which $Q_a$ is universal on $M_n(\Z)$ for every pairwise coprime
$m$-tuple of integers. Thus $\gcd(a_i,a_j)=1$ whenever $i\ne j$.
We allow both negative and zero coefficients. Lee classified universal
diagonal forms on $M_2(\Z)$ and obtained $f(2)=4$. Koo and Lee~\cite{KooLee2025}
proved $f(3)\le5$ and $f(n)\le6$ for $n\ge4$. We determine $f(n)$
in all remaining orders.

\begin{theorem}\label{thm:main}
For every $n\ge2$, we have $f(n)=4$. More precisely, if
$a_1,a_2,a_3,a_4$ are pairwise coprime integers, then every $A\in M_n(\Z)$
can be written as
\[
 A=a_1X_1^2+a_2X_2^2+a_3X_3^2+a_4X_4^2,\qquad X_i\in M_n(\Z).
\]
The ternary form $X^2+Y^2+4Z^2$ does not represent
$\diag(3,1,\ldots,1)$.
\end{theorem}

The proof of the lower bound uses a trace congruence modulo four.
The main difficulty in the upper bound is to control the two diagonal
blocks simultaneously. If $Y$ and $Z$ are the upper-right and lower-left
blocks of a matrix, then $YZ$ and $ZY$ contribute equally to the traces
of the diagonal blocks of its square. We first arrange the required
trace difference using the other blocks. We then show that the trace
identity is the only restriction on the linear equations for the four
upper-right blocks.

Section~\ref{sec:reduction} proves the lower bound and reduces the
coefficients to three odd integers and one nonzero even integer.
Section~\ref{sec:common} gives the coefficient vectors used in both
block constructions. In even order we use two blocks of the same
size and adjust the trace difference by scalar shifts
(Section~\ref{even:section}). In odd order we seek a unimodular basis in which
the lower-left block has full column rank. If no such basis exists,
we split off a scalar block of order three and apply the even case
to the remaining block, if any
(Section~\ref{sec:odd-orders}). Section~\ref{sec:completion} gives the
consequences for residue rings and the $p$-adic integers.

We write $M_{r,s}(R)$ for the $r$-by-$s$ matrices over $R$.
The symbols $I_d$, $e_j$ and $E_{ij}$ denote an identity matrix,
a standard basis vector and a matrix unit, respectively. A bar denotes
reduction modulo two. For fixed coefficients, representability is
preserved by unimodular similarity and by direct sums, since these
operations can be applied to the representing matrices.

\section{The lower bound and preliminary reductions}\label{sec:reduction}

\subsection{A trace obstruction modulo four}\label{sec:lower}

Lee~\cite[Section~2]{Lee2018} used $\diag(1,3)$ and $\diag(0,2)$
to rule out the sum and the difference of two squares modulo four
in order two. The following observation gives both obstructions in
every order.

\begin{lemma}\label{lem:trace}
Let $X,B\in M_n(\Z)$. If $X^2\equiv B\pmod2$, then
$\tr(X^2)\equiv\tr(B^2)\pmod4$.
\end{lemma}
\begin{proof}
We use the special case
\begin{equation}\label{eq:trace-four}
 \tr(X^4)\equiv\tr(X^2)\pmod4
\end{equation}
of \cite[Corollary~4.5]{ByszewskiGraffWard2021}. For a direct proof,
write $X=(x_{ij})$ and group the terms $x_{ij}x_{jk}x_{k\ell}x_{\ell i}$
in $\tr(X^4)$ by cyclic rotation of $(i,j,k,\ell)$. Orbits of size four
contribute multiples of four. The other orbits give
\[
 \tr(X^4)\equiv \sum_i x_{ii}^4+2\sum_{i<j}(x_{ij}x_{ji})^2
 \equiv \sum_i x_{ii}^2+2\sum_{i<j}x_{ij}x_{ji}=\tr(X^2)\pmod4.
\]
Here $u^4\equiv u^2\pmod4$ and $u^2\equiv u\pmod2$ for every integer $u$.
Writing $X^2=B+2D$ gives
$\tr(X^4)=\tr(B^2)+4\tr(BD)+4\tr(D^2)$ by cyclicity. The claim follows.
\end{proof}

If $X^2+Y^2\equiv I_n\pmod2$, apply Lemma~\ref{lem:trace} to
$Y^2\equiv I_n-X^2\pmod2$ and use \eqref{eq:trace-four} to obtain
\[
 \tr(Y^2)\equiv\tr\bigl((I_n-X^2)^2\bigr)
 \equiv n-\tr(X^2)\pmod4.
\]
Thus $\tr(X^2+Y^2)\equiv n\pmod4$. The matrix $I_n+2E_{11}$ has
trace $n+2$, so it cannot be a sum of two squares modulo four.
It follows that the pairwise coprime tuple $(1,1,4)$ fails over $\Z$.
The same target excludes $(1,1)$ and $(1)$ by setting the unused
variables equal to zero. Hence $f(n)\ge4$.

We will also use the corresponding observation for a difference.
If $X^2\equiv Y^2\pmod2$, Lemma~\ref{lem:trace} and
\eqref{eq:trace-four} give
$\tr(X^2)\equiv\tr(Y^4)\equiv\tr(Y^2)\pmod4$.
Consequently $2E_{11}$ cannot be a difference of two squares modulo four.

\subsection{Order two and zero coefficients}

Every pairwise coprime quadruple contains at least three odd coefficients.
For completeness we give the part of Lee's fixed-trace construction
\cite[Section~2]{Lee2018} that we need.

\begin{lemma}\label{base:order-two}
If $a,b,c$ are pairwise coprime odd integers, then
$aX^2+bY^2+cZ^2$ is universal on $M_2(\Z)$.
\end{lemma}
\begin{proof}
For a target $\left(\begin{smallmatrix}p&q\\r&s\end{smallmatrix}\right)$, choose
$\tau=1$ if $p-s$ is even and $\tau=2$ otherwise. Put
$\alpha=ac$, $\beta=b\tau$, and
$k=(p-s+ac^2+b\tau^2)/2$. We have $k\in\Z$ and
$\gcd(\alpha,\beta)=1$, so choose integral solutions to
\[
 \alpha x+\beta u=k,\qquad \alpha y+\beta v=q,\qquad
 \alpha z+\beta w=r.
\]
Since $\gcd(\beta,c)=1$, shifting $(y,v)$ by a multiple of
$(\beta,-\alpha)$ lets us assume $y\equiv1\pmod c$.
Let $R=a(x^2+yz)+b(u^2+vw)-p$.
Shifting $(z,w)$ by $h(\beta,-\alpha)$ changes $R$ by
$h(ay\beta-bv\alpha)\equiv hay\beta\pmod c$. Since
$\gcd(ay\beta,c)=1$, we can make $c\mid R$. With $z,w,R$ denoting
the resulting values, the matrices
\[
 X=\begin{pmatrix}x&y\\z&c-x\end{pmatrix},\qquad
 Y=\begin{pmatrix}u&v\\w&\tau-u\end{pmatrix},\qquad
 Z=\begin{pmatrix}0&-R/c\\1&0\end{pmatrix}
\]
give the representation. Indeed, $aX^2+bY^2$ has off-diagonal
entries $q,r$, diagonal difference $p-s$, and top-left entry
$p+R$, while $cZ^2=-RI_2$.
\end{proof}

\begin{lemma}\label{base:zero-coefficients}
For $n\ge2$, a pairwise coprime quadruple with a zero coefficient
is universal on $M_n(\Z)$.
\end{lemma}
\begin{proof}
The other three coefficients are $\pm1$. When their signs agree,
Vaserstein's theorem~\cite{Vaserstein1986} applies to the target
or its negative. For mixed signs, permutation and a simultaneous
sign change reduce the problem to $(1,1,-1)$.

Let $h=n$ if $n$ is odd and $h=n+1$ otherwise. Take $R$ to be
the companion matrix of $T^n-1$ in the first case and of
$1+T+\cdots+T^n$ in the second. In each case the chosen polynomial
divides $T^h-1$, so $R^h=I_n$ with $h$ odd. For the automorphism $\sigma(B)=RBR^{-1}$ of $M_n(\Z)$
define $\mathcal D=\sum_{j=0}^{h-1}(-1)^j\sigma^j$. Then
$(1+\sigma)\mathcal D=1+\sigma^h=2\,\mathrm{id}$.
Modulo two, $\overline{\mathcal D}$ maps onto the centralizer of
$\bar R$. Indeed, its values are fixed by $\bar\sigma$, and it
fixes every invariant matrix because $h$ is odd. The centralizer
is $\F_2[\bar R]$, since an operator commuting with a
companion matrix agrees with a polynomial in that matrix on a
cyclic vector and hence on a cyclic basis. Every element $P(\bar R)$
of this algebra is a square, as
$P(\bar R^{(h+1)/2})^2=P(\bar R^{h+1})=P(\bar R)$.

Given $A$, choose $Y\in\Z[R]$ such that
$\bar Y^2=\overline{\mathcal D}(\bar A-\bar R^2)$.
For $B=A-R^2-Y^2$ we then have $\mathcal D(B)\equiv0\pmod2$,
since $\overline{\mathcal D}$ fixes $\bar Y^2$. Thus
$Z=\tfrac12\mathcal D(B)R^{-1}$ is integral and
$RZ+ZR=\tfrac12(1+\sigma)\mathcal D(B)=B$.
It follows that $A=(Z+R)^2+Y^2-Z^2$.
\end{proof}

Permute the coefficients so that the first three are odd. For $n=2$,
apply Lemma~\ref{base:order-two} to these three coefficients and
set $X_4=0$. By Lemma~\ref{base:zero-coefficients}, we may now assume
that all four coefficients are nonzero. If all four are odd, replacing $a_4$ by
$4a_4$ preserves pairwise coprimality. A representation for the new
tuple gives one for the original tuple by replacing $X_4$ by $2X_4$.
Thus throughout Sections~\ref{sec:common}--\ref{sec:odd-orders} we assume
\begin{equation}\label{eq:normal}
 a_i\ne0,\qquad \gcd(a_i,a_j)=1\ (i\ne j),\qquad
 a_1,a_2,a_3\ \text{odd},\quad a_4\ \text{even}.
\end{equation}

\section{The common block construction}\label{sec:common}

Write $n=r+s$ and partition the target and the unknowns as
\[
 A=\begin{pmatrix}P&Q\\ R&S\end{pmatrix},\qquad
 X_i=\begin{pmatrix}A_i&Y_i\\ Z_i&B_i\end{pmatrix},
 \qquad P,A_i\in M_r(\Z),\quad S,B_i\in M_s(\Z).
\]
In the rest of the proof, sums over $i$ run from $1$ to $4$ unless
otherwise indicated. The lower-left block of $\sum_i a_iX_i^2$ is
independent of $Y_i$. So is the difference of the diagonal traces,
since $\tr(Y_iZ_i)=\tr(Z_iY_i)$. We must therefore arrange that
\begin{equation}\label{eq:two-constraints}
 \sum_i a_i(Z_iA_i+B_iZ_i)=R,\qquad
 \sum_i a_i\bigl(\tr(A_i^2)-\tr(B_i^2)\bigr)=\nu,
\end{equation}
where $\nu=\tr P-\tr S$. Put $P'=P-\sum_i a_iA_i^2$ and
$S'=S-\sum_i a_iB_i^2$. Once \eqref{eq:two-constraints} holds,
$\tr P'=\tr S'$ and the remaining equations are linear in the $Y_i$.
In the order of the two diagonal blocks followed by the upper-right
block, these equations are
\begin{equation}\label{eq:block-map}
 \cL(Y)=\sum_i a_i\bigl(Y_iZ_i,\ Z_iY_i,\ A_iY_i+Y_iB_i\bigr)
       =(P',S',Q).
\end{equation}

\begin{lemma}\label{lin:smith}
For fixed integral blocks $A_i,B_i,Z_i$, suppose that modulo every
prime $p$ the map $\cL$ in \eqref{eq:block-map} attains every triple
$(P',S',Q)$ with $\tr P'=\tr S'$. Then it attains every such triple
over $\Z$.
\end{lemma}
\begin{proof}
The homomorphism $(P',S',Q)\mapsto\tr P'-\tr S'$ has the section
$h\mapsto(hE_{11},0,0)$. Its kernel is therefore a direct summand
of the group of triples and reduces modulo $p$ to the full space of
equal-trace triples. Regard $\cL$ as a map into this kernel. In its
Smith normal form a zero row would prevent surjectivity modulo every
prime, and a nonunit invariant factor would prevent surjectivity
modulo any prime dividing it. Hence all rows have unit pivots.
\end{proof}

For $u,v\in\Z^4$ put
\[
 B(u)=(a_1u_1,\ldots,a_4u_4),\qquad
 \langle u,v\rangle_a=\sum_i a_i u_i v_i,\qquad
 q_a(u)=\langle u,u\rangle_a
\]
where $B(u)$ is a row vector. Linearly independent rows $B(u)$ modulo
$p$ allow us to prescribe the corresponding sums $\sum_i a_iu_iY_i$
independently over $\Fp$, one entry at a time. We will use four rows.
If $p$ divides some $a_i$, every row vanishes in position $i$ modulo
$p$, so at most three can be independent. We arrange that
whenever the rank drops, the fourth row is a specified multiple of
the first. The parameter $g$ will be needed only in odd order.

\Needspace{12\baselineskip}
\begin{lemma}\label{lem:coefficients}
Assume \eqref{eq:normal}. For every integer $g\ge1$ there exist
$z_0,z_1,z_2,c\in\Z^4$ satisfying \textup{(i)}--\textup{(iii)} below,
where $b_j=B(z_j)$, $H=q_a(c)$ and $\Delta$ is the determinant
with rows $b_0,b_1,b_2,B(c)$ in that order.
\begin{enumerate}[label=\textup{(\roman*)}]
\item The first three coordinates of $z_0,z_1,z_2,c$ reduce modulo
two to $e_1,e_2,e_3,e_1$, respectively. Moreover,
$\langle c,z_j\rangle_a=\delta_{0j}$ for $0\le j\le2$,
$H$ is odd and $\gcd(H,g)=1$.
\item The rows $b_0,b_1,b_2$ are independent modulo every prime,
and $\Delta\ne0$. For each prime $p\mid\Delta$, we have in $\Fp$
\[
 B(c)=H b_0,\qquad Hq_a(z_0)=1,\qquad
 \langle z_0,z_1\rangle_a=\langle z_0,z_2\rangle_a=0.
\]
\item For each odd prime $p\mid\Delta$, we have
$q_a(z_0+z_2)\not\equiv0\pmod p$.
\end{enumerate}
\end{lemma}
\begin{proof}
Choose
\[
 x=|a_2a_3|\prod_{\substack{p\mid g\\p\nmid a_4}}p,\qquad
 c=(x,0,0,1),\qquad H=a_1x^2+a_4,
\]
where the product runs over primes. Then $x$ is odd and coprime
to $a_4$. If $p\mid g$, then $H$ reduces to $a_1x^2$ when $p\mid a_4$
and to $a_4$ otherwise. In either case $p\nmid H$.

Since $\gcd(a_1x^2,2a_4)=1$, we can choose a multiple $u$ of $x$
such that $a_1xu\equiv1\pmod{2|a_4|}$. Then $u$ is odd and
$v=(1-a_1xu)/a_4$ is even. Set
\[
 z_0=(u,0,0,v),\qquad b=(a_4,0,0,-a_1x),\qquad
 z_1=e_2+b,\qquad z_2'=e_3+b.
\]
We will take $z_2=z_2'+h z_1$ for an even integer $h$. The required
parities and pairings with $c$ follow from $a_1xu+a_4v=1$ and
$\langle c,b\rangle_a=0$.

Adding $h z_1$ to $z_2'$ changes neither the row rank nor $\Delta$.
If $p\nmid a_2a_3$, coordinates two and three distinguish $B(z_1)$
and $B(z_2')$, while $B(z_0)$ is nonzero by its pairing with $c$.
If $p\mid a_2a_3$, exactly one of $B(z_1)$ and $B(z_2')$ reduces
to $B(b)$ and the other retains a nonzero entry in coordinate two
or three. In coordinates one and four the determinant of $B(z_0)$
and $B(b)$ is $-a_1a_4(a_1xu+a_4v)=-a_1a_4$, a unit modulo $p$.
Thus $b_0,b_1,b_2$ are independent in both cases.

Put $D=u-xv$. Expanding the determinant and using $a_1xu+a_4v=1$ gives
\[
 \Delta=a_1a_2a_3a_4D,\qquad c=Hz_0-Db,\qquad
 B(b)=a_1a_4(1,0,0,-x).
\]
Since $D$ is odd, $\Delta\ne0$. Also $a_2a_3\mid x\mid D$.
Thus every prime $p\mid\Delta$ divides $a_1a_4D$, so $B(c)=Hb_0$
in $\Fp$. Evaluating this row identity on $z_0,z_1,z_2$ yields
all the other identities in \textup{(ii)}.

Finally, let $p$ be an odd prime dividing $\Delta$. Since
$q_a(b)=a_1a_4H$, in $\Fp$ we have
\[
 q_a(z_0+z_2'+h z_1)=H^{-1}+a_3+a_2h^2+a_1a_4H(1+h)^2.
\]
If the coefficient of $h$ vanishes then $p\mid a_1a_4$, so the
coefficient of $h^2$ is $a_2\ne0$ in $\Fp$. Thus there are at
most two roots, which we can avoid even for $p=3$. The Chinese
remainder theorem gives a single even $h$ with the required residues.
\end{proof}

\section{Even order}\label{even:section}

Let $n=2d$ with $d\ge2$, and use blocks of size $d$. Take the
vectors of Lemma~\ref{lem:coefficients} with $g=1$. We first identify
a linear map whose image is precisely the space required in
Lemma~\ref{lin:smith}. Write
\[
 N=\sum_{j=1}^{d-1}E_{j,j+1},\qquad E=E_{11},\qquad
 F=I_d-E,\qquad D_t=E_{d1}+tE.
\]

\begin{lemma}\label{even:linear-kernel}
Let $\mathbb K$ be a field, $t\in\mathbb K$ and $K\in M_d(\mathbb K)$
with $KE=0$. The image of the map on $M_d(\mathbb K)^3$ given by
\[
 (U,V,W)\longmapsto (U+VN+WE,\ U+NV+EW,\ KU+VD_t+WF)
\]
consists of all triples whose first two components have equal traces.
\end{lemma}
\begin{proof}
The trace equality is immediate. Since the equal-trace space
has codimension one, it suffices to show that the kernel has dimension
one. In the kernel we have
\[
 U=-VN-WE,\qquad VN-NV+WE-EW=0,\qquad KU+VD_t+WF=0.
\]
Write $v_j=Ve_j$. Multiplying column $j$ of the middle equation
on the left by $F$ gives
\[
 Fv_{j-1}=FNFv_j\qquad(2\le j\le d),
\]
since $NE=0$. As $(FNF)^{d-1}=0$, we get $Fv_1=0$. Column one gives
$FWe_1=Nv_1=0$, so $WE=wE$ for some $w\in\mathbb K$.

Substitution now gives $-KVN+VD_t+WF=0$, since $KE=0$. Its first
column gives $v_d+tv_1=0$, whence $Fv_d=0$. The recurrence yields
$FV=0$, so $KV=NV=0$. Columns $2,\ldots,d$ of the last equation
then give $WF=0$. Hence $W=wE$ and the middle kernel equation
reduces to $VN=0$. Thus $v_1,\ldots,v_{d-1}$ vanish, and so does
$v_d=-tv_1$. Conversely, every triple $(-wE,0,wE)$ belongs to the
kernel, as claimed.
\end{proof}

\subsection{The choice of blocks}

We may assume that $R_{11}$ is even. Indeed, move an even entry
of the first column of $R$ to the first row if possible. If all
entries in that column are odd, add the second row to the first.
The row operation $R\mapsto LR$ is realized by conjugating $A$
by $\diag(I_d,L)$.

Fix an integer $t$ and a column $j=(j_1,\ldots,j_d)^{\trans}$, to be
chosen below. Write $J=je_1^{\trans}$ and set
\begin{align*}
 Z_i&=(z_0)_iI_d+(z_1)_iN+(z_2)_iE,\\
 T_i&=(z_1)_iD_t+(z_2)_iF,\qquad L_i=T_i+Z_iJ,\\
 K&=R-\sum_i a_i L_iZ_i.
\end{align*}
We choose opposite scalar shifts in the diagonal blocks,
\[
 A_i=c_iK+\alpha_iI_d,\qquad B_i=L_i-\alpha_iI_d,\qquad
 \alpha_i\in\Z.
\]
The shifts cancel in both off-diagonal blocks of $X_i^2$.
Since $\sum_i a_ic_iZ_i=I_d$ by Lemma~\ref{lem:coefficients},
we have $\sum_i a_i(Z_iA_i+B_iZ_i)=K+\sum_i a_iL_iZ_i=R$.

For the linear equations put
\[
 (U,V,W,C)=\sum_i a_i\bigl((z_0)_iY_i,(z_1)_iY_i,(z_2)_iY_i,c_iY_i\bigr).
\]
The first component of $\cL(Y)$ is $U+VN+WE$. In the last component,
$\sum_i a_iY_iZ_iJ$ is the first component multiplied on the right
by $J$. Thus \eqref{eq:block-map} is equivalent to
\begin{equation}\label{even:block-output}
 (U+VN+WE,\ U+NV+EW,\ KC+VD_t+WF)=(P',S',Q-P'J).
\end{equation}
At primes dividing $\Delta$, the relation $C=HU$ will allow us to
apply Lemma~\ref{even:linear-kernel} provided $KE=0$ modulo those primes.

It remains to adjust the trace difference. The terms in
$\alpha_i^2$ cancel because the blocks have equal size. With
\[
 \delta=H\tr(K^2)-\sum_i a_i\tr(L_i^2),\qquad
 s_i=c_i\tr K+\tr L_i,
\]
the second condition in \eqref{eq:two-constraints} becomes
\begin{equation}\label{even:trace-adjustment}
 \delta+2\sum_i a_i\alpha_i s_i=\nu.
\end{equation}
Since $\tr J=\tr(EJ)=j_1$ and $\tr(NJ)=j_2$, the row of coefficients is
\begin{equation}\label{even:row}
 (a_is_i)_{i=1}^4=j_1 b_0+(t+j_2)b_1+(d-1+j_1)b_2+(\tr K)B(c).
\end{equation}

\subsection{Choosing the parameters}

We restrict $t+j_2$ to $\{1,2\}$. Either value is a unit at every
odd prime, and the choice between them controls the parity in
\eqref{even:trace-adjustment}.

\begin{lemma}\label{even:parameter-selection}
If $R_{11}$ is even, one can choose $j\in\Z^d$ and $t\in\Z$ so that
\[
 KE\equiv0\pmod p\quad(p\mid\Delta),\qquad
 \delta\equiv\nu\pmod2,\qquad
 \gcd(a_1s_1,a_2s_2,a_3s_3,a_4s_4)=1.
\]
\end{lemma}
\begin{proof}
Write $t=\tau-j_2$ with $\tau\in\{1,2\}$. Set $z_+=z_0+z_2$,
$\lambda=\langle z_1,z_+\rangle_a$ and
\[
 M=\sum_i a_i(z_+)_iZ_i
   =\langle z_0,z_+\rangle_a I_d+\lambda N+\langle z_2,z_+\rangle_a E.
\]
Since $Z_ie_1=(z_+)_i e_1$ and $T_ie_1=(z_1)_i(e_d+te_1)$,
we have $Ke_1=Re_1-Mj-\lambda(e_d+te_1)$. Thus for each prime
$p\mid\Delta$ we must solve
\begin{equation}\label{even:first-column}
 (M-\lambda E_{12})j\equiv Re_1-\lambda(e_d+\tau e_1)\pmod p.
\end{equation}

\emph{The prime two.}
Work in $\F_2$. The first three pairs $(Z_i,T_i)$ are $(I_d,0)$,
$(N,D_t)$ and $(E,F)$, and $a_4=0$. Thus $\lambda=0$ and $M=I_d+E$.
Since $R_{11}=0$, equation~\eqref{even:first-column} fixes
$j_i=R_{i1}$ for $i>1$ and leaves $j_1$ free. Here
\[
 K=R-D_tN-J-NJN-EJE.
\]
We have $D_tN=E_{d2}+tE_{12}$, $NJN=(Nj)e_2^{\trans}$ and
$\tr J=\tr(EJE)$. Consequently
\[
 k_0:=\tr K=
 \begin{cases}
 \tr R+1,&d=2,\\
 \tr R+j_3,&d\ge3.
 \end{cases}
\]
In particular, $k_0$ is independent of both $j_1$ and $\tau$.
Set $j_1=1+k_0$, so $s_1=1$. Over $\F_2$ we have
$\tr(B^2)=\tr B$ for every square matrix $B$. Since
$H=1$, $\tr L_1=j_1$, $\tr L_2=\tau$ and $\tr L_3=d-1+j_1$, it follows
that $\delta=k_0+\tau+d-1$. Choose $\tau\in\{1,2\}$ so that
$\delta\equiv\nu\pmod2$.

\emph{Odd primes dividing $\Delta$.}
For each such prime the matrix on the left of
\eqref{even:first-column} is upper triangular. Its first diagonal
entry is $q_a(z_+)$, and the remaining entries on the diagonal are
$\langle z_0,z_+\rangle_a=H^{-1}$ in $\Fp$. All are nonzero by
Lemma~\ref{lem:coefficients}. Solve \eqref{even:first-column}
with the same $\tau$, combine the residues of $j$ by the Chinese
remainder theorem, and set $t=\tau-j_2$ over $\Z$.

\emph{Primitivity.}
The row in \eqref{even:row} is nonzero modulo two because $a_1s_1$
is odd. At any odd prime the coefficient of $b_1$ is the unit $\tau$.
If $p\nmid\Delta$, all four rows are independent. If $p\mid\Delta$,
then $B(c)=Hb_0$ and the first three rows are independent. Thus the
row is nonzero modulo every prime, which proves the gcd assertion.
\end{proof}

\begin{proposition}\label{even:normalized-universality}
Assume \eqref{eq:normal}. Then $Q_a$ is universal on $M_{2d}(\Z)$
for every $d\ge1$.
\end{proposition}
\begin{proof}
Lemma~\ref{base:order-two} handles $d=1$. For $d\ge2$ arrange
$R_{11}$ even as above and choose $j,t$ by
Lemma~\ref{even:parameter-selection}. B\'ezout's identity gives
integers $\alpha_i$ with $\sum_i a_i\alpha_i s_i=(\nu-\delta)/2$.
Both conditions in \eqref{eq:two-constraints} now hold.

To apply Lemma~\ref{lin:smith}, fix a prime $p$ and arbitrary
$P',S',Q$ over $\Fp$ with $\tr P'=\tr S'$. If $p\nmid\Delta$,
we can prescribe $U,V,W,C$ independently. Take $C=0$ and solve
\eqref{even:block-output} by Lemma~\ref{even:linear-kernel} with
the zero matrix in place of $K$. If $p\mid\Delta$, we can prescribe
$U,V,W$ freely and then $C=HU$ by Lemma~\ref{lem:coefficients}.
Since $(HK)E=0$ in $\Fp$, Lemma~\ref{even:linear-kernel} applies
with $HK$ in place of $K$. Thus $\cL$ is surjective onto the
equal-trace triples modulo every prime. Lemma~\ref{lin:smith}
gives an integral solution, and conjugating back represents $A$.
\end{proof}

\section{Odd order}\label{sec:odd-orders}

Let $n=2r+1$ with $r\ge1$ and put $s=r+1$. We first show that
after a unimodular change of basis we can either split off a scalar
block of order three or arrange that $\rank_{\Q}R=r$.

\subsection{A rank alternative}

Over $\Q$, the condition $\dim(W+AW)=2\dim W$ says that a basis of
$W$ is a free set for $A$ in the sense of Barr\'ia and
Halmos~\cite[pp.~373--374]{BarriaHalmos1984}. Their criterion gives the
rational part of the next lemma. See also Sourour~\cite{Sourour1986}
on anti-invariant subspaces. We give a direct proof that includes
the passage to an integral basis. Recall that a saturated sublattice
$L\subseteq\Z^n$ is a direct summand, since $\Z^n/L$ is finitely
generated and torsion-free, hence free.

\Needspace{4.5\baselineskip}
\begin{lemma}\label{odd:border-alternative}
Let $A\in M_{2r+1}(\Z)$ with $r\ge1$. Exactly one of the following holds.
\begin{enumerate}[label=\textup{(\roman*)}]
\item In some unimodular basis the lower-left $(r+1)\times r$ block of $A$ has rank $r$ over $\Q$.
\item For some $\lambda\in\Z$, one has $\rank_{\Q}(A-\lambda I)<r$.
\end{enumerate}
\end{lemma}
\begin{proof}
Choose $k$ maximal such that $x_1,Ax_1,\ldots,x_k,Ax_k$ are
linearly independent for some $x_1,\ldots,x_k\in\Q^{2r+1}$. Then
$k\le r$. If $k=r$, let $W$ be the span of $x_1,\ldots,x_r$.
The vectors $Ax_1,\ldots,Ax_r$ are independent modulo $W$.
Clearing denominators shows that
$W\cap\Z^{2r+1}$ has rank $r$. It is saturated, so an integral basis
extends to a unimodular basis of $\Z^{2r+1}$. In this basis the
lower-left block represents $W\to\Q^{2r+1}/W$, $x\mapsto Ax+W$,
which is injective.

Suppose $k<r$ and let $U$ be the span of the $2k$ vectors. Write
$\pi$ for the projection onto $\Q^{2r+1}/U$. The choice of $k$ gives
$\pi(Av)\in\Q\pi(v)$ whenever $\pi(v)\ne0$. For $u\in U$, comparing
$v$ and $v+u$ shows that $\pi(Au)$ lies in $\Q\pi(v)$ for every
$v$ with $\pi(v)\ne0$. Since $\dim(\Q^{2r+1}/U)\ge3$, the intersection of
these lines is zero. Thus $U$ is $A$-invariant, and the induced
map on the quotient preserves every line. Applying it to basis vectors and
their pairwise sums shows it is multiplication by some $\lambda\in\Q$.
The characteristic polynomial of $A$ is monic integral and has
root $\lambda$, so $\lambda\in\Z$.

Set $T=A-\lambda I$. Its image lies in $U$. If $k=0$, then
$U=0$ and $T=0$, giving \textup{(ii)}. For $k\ge1$ the vectors
$x_1,Tx_1,\ldots,x_k,Tx_k$ form a basis of $U$. Suppose $\rank T>k$. Then some vector in the image of $T$ has a nonzero
$x_i$ coordinate for some $i$, since the $Tx_j$ span only $k$
dimensions. We can take this vector to be $Tv$ with $v\notin U$.
Indeed, vectors outside $U$ span the ambient space, as each $u\in U$
is the difference of $v_0+u$ and $v_0$ for any $v_0\notin U$.
Let $U_i$ be spanned by the pairs other than the $i$th. Then
$Tv$ and $Tx_i$ are independent modulo $U_i$.

Choose $w\notin U+\Q v$, possible since $\dim U=2k\le2r-2$.
At least one of $Tw$ and $T(w+x_i)$ is independent of $Tv$
modulo $U_i$, since their difference is $Tx_i$. Replacing $w$ by
$w+x_i$ if necessary, we obtain $v,w$ independent modulo $U$ and
$Tv,Tw$ independent modulo $U_i$. Projecting a relation first
modulo $U$ and then modulo $U_i$ shows that $v,Tv,w,Tw$ are
independent modulo $U_i$. The other $k-1$ pairs therefore extend
to $k+1$ independent pairs for $T$, hence also for $A$. This
contradicts maximality, so $\rank T\le k<r$.

Finally, a lower-left block of a conjugate of $A$ is unchanged
on subtracting $\lambda I$. Its rank is at most $\rank(A-\lambda I)$,
so the alternatives are mutually exclusive.
\end{proof}

In case \textup{(ii)} of Lemma~\ref{odd:border-alternative}, put $T=A-\lambda I$ and $k=\rank_{\Q} T<r$.
We claim that a scalar block of order three splits off over $\Z$.
For $k=0$ this is immediate. Otherwise, extend a basis of the
saturated integral kernel of $T$ to a unimodular basis. In these
coordinates
\[
 T=\begin{pmatrix}0&D\\0&C\end{pmatrix},\qquad D\in M_{n-k,k}(\Z).
\]
The integral left kernel of $D$ is saturated and has rank at least
$n-2k\ge3$. Extend a basis of this left kernel to the rows of
$L\in\GL_{n-k}(\Z)$. Conjugation by $\diag(L,I_k)$ replaces $D$
by $LD$ and keeps the first $n-k$ columns zero. Thus the first
three rows and columns of the conjugate of $T$ are zero. It follows
that $A$ is integrally similar to $\lambda I_3\oplus A'$.
If $n>3$, the remaining block $A'$ has even order $n-3\ge2$ and is
covered by Proposition~\ref{even:normalized-universality}. For $n=3$
there is no remaining block.

\Needspace{8\baselineskip}
\subsection{A scalar congruence and the block of order three}

We need the following congruence both for scalar targets and for the full-rank case.

\begin{lemma}\label{arith:finite-congruence}
Assume \eqref{eq:normal}. For every positive odd integer $D$ and every
integer $M$, there is $\eta\in\Z^4$ with
$q_a(\eta)\equiv M\pmod{4D}$.
\end{lemma}
\begin{proof}
For each odd prime $p\mid D$, take three coefficients
$\alpha,\beta,\gamma$ that are units modulo $p$ and set the
unused coordinate to zero. Set the coordinate of $\gamma$ to $1$.
The sets $\{\alpha x^2:x\in\Fp\}$ and
$\{M-\gamma-\beta y^2:y\in\Fp\}$ each have $(p+1)/2$ elements,
so they intersect. At a solution modulo $p^e$, increasing
the coordinate of $\gamma$ by $p^e j$ changes the value by
$2\gamma p^e j$ modulo $p^{e+1}$, since this coordinate is $1$
modulo $p$. As $2\gamma$ is a unit, we can lift successively to every
required power of $p$.

Modulo four, if the first three coefficients all have the same
residue $\delta$, the subsets of sizes $0,1,2,3$ give all
residues. Otherwise the residues are $\delta,\delta,-\delta$
in some order. The empty set, the two types of singleton and the
equal pair give $0,\delta,-\delta,2\delta$. Taking the variables to
be zero or one gives the desired value modulo four. Combine the
solutions by the Chinese remainder theorem.
\end{proof}

\begin{lemma}\label{base:scalar-three}
Under \eqref{eq:normal}, the form $Q_a$ represents every scalar
matrix in $M_3(\Z)$.
\end{lemma}
\begin{proof}
Write $D=|a_1a_2a_3|$. For the target $\lambda I_3$ choose
$\eta\in\Z^4$ with $q_a(\eta)\equiv\lambda\pmod{4D}$ by
Lemma~\ref{arith:finite-congruence}. Put $L=(\lambda-q_a(\eta))/2$.
Each of $a_1,a_2,a_3$ divides $L$. For $1\le i\le3$, let $X_i$
act as $\eta_i$ on the $i$th coordinate, and on its two-coordinate
complement take the block
\[
 \begin{pmatrix}0&\eta_i^2+L/a_i\\1&0\end{pmatrix}.
\]
Then $a_iX_i^2=a_i\eta_i^2I_3+L(I_3-E_{ii})$.
Taking $X_4=\eta_4I_3$ gives $q_a(\eta)I_3+2LI_3=\lambda I_3$.
\end{proof}

\subsection{Two facts about rectangular matrices}

We turn to case \textup{(i)} of Lemma~\ref{odd:border-alternative}.
Put $E_0=\binom{I_r}{0}$ and $F_0=\binom{0}{I_r}$.

\begin{lemma}\label{odd:moment}
Let $\mathcal R$ be a commutative ring, $G\in\GL_s(\mathcal R)$,
$E=GE_0$ and $F=GF_0$. The map
\[
 (U,V)\longmapsto(UE+VF,EU+FV)
\]
is an isomorphism from $M_{r,s}(\mathcal R)^2$ onto the pairs
$(P,S)\in M_r(\mathcal R)\oplus M_s(\mathcal R)$ with $\tr P=\tr S$.
\end{lemma}
\begin{proof}
First take $G=I_s$. For $1\le i,j\le r$ write $L_{ij}=P_{ij}-S_{ij}$.
With $V_{0j}=0$, the equations read
\[
\begin{aligned}
 U_{ij}&=S_{ij}-V_{i-1,j} &&(1\le i\le r,\ 1\le j\le s),\\
 V_{i,j+1}&=L_{ij}+V_{i-1,j} &&(1\le i,j\le r),\\
 V_{rj}&=S_{sj} &&(1\le j\le s).
\end{aligned}
\]
For $1\le j\le r$, the recurrence expresses $V_{rj}$ as $V_{r-j+1,1}$
plus a sum of known entries of $L$. Thus the first $r$ bottom-row
conditions determine the first column of $V$. The last condition holds
because $V_{rs}=\sum_{i=1}^r L_{ii}=S_{ss}$ by trace equality.
The recurrence now determines $V$ and then $U$ uniquely. For general
$G$, solve the case $G=I_s$ with target $(P,G^{-1}SG)$ and multiply
both solution matrices on the right by $G^{-1}$.
\end{proof}

We will choose $G$ by prescribing its residues at two coprime moduli.

\begin{lemma}\label{lin:reduction}
For $d,m\ge2$, the reduction $\SL_d(\Z)\to\SL_d(\Z/m\Z)$ is
surjective. If the maximal minors of $R\in M_{d,d-1}(\Z)$ generate
the unit ideal modulo $m$, then $R\bmod m$ can be completed by one
column to a determinant-one matrix modulo $m$.
\end{lemma}
\begin{proof}
Over $\Z/p^e\Z$ a unimodular column has a unit entry.
Signed row interchanges, reciprocal unit scalings and row additions
can therefore reduce it to $e_1$. All these operations are products
of elementary row additions. Indeed, for a unit $u$ put
\[
 W(u)=\begin{pmatrix}0&u\\-u^{-1}&0\end{pmatrix}
 =\begin{pmatrix}1&u\\0&1\end{pmatrix}
  \begin{pmatrix}1&0\\-u^{-1}&1\end{pmatrix}
  \begin{pmatrix}1&u\\0&1\end{pmatrix}.
\]
Then $W(1)$ gives a signed interchange and $W(u)W(-1)=\diag(u,u^{-1})$.
Induction on the lower-right block, followed by clearing the first
row, proves elementary generation. By the Chinese remainder theorem
an elementary matrix in one prime-power factor and the identity
in all other factors lift to a single integral elementary matrix.
This proves surjectivity. For the completion assertion, expansion
along the last column shows that the attainable determinants form
the ideal generated by the maximal minors of $R$.
\end{proof}

\subsection{The full-rank case}

\begin{proposition}\label{odd:full-border}
Assume \eqref{eq:normal} and let $A\in M_{2r+1}(\Z)$ have a lower-left
$(r+1)$-by-$r$ block $R$ of rank $r$ over $\Q$. Then $Q_a$ represents $A$.
\end{proposition}
\begin{proof}
Let $g>0$ be the gcd of the maximal minors of $R$, and choose the
vectors in Lemma~\ref{lem:coefficients} for this $g$. Put
\[
 \zeta=z_0+z_1,\qquad \omega=z_2,\qquad d=z_1,\qquad
 \kappa=q_a(d),\quad \beta=\langle\zeta,d\rangle_a,\quad
 \gamma=\langle\omega,d\rangle_a.
\]
Then $\langle c,\zeta\rangle_a=1$ and
$\langle c,\omega\rangle_a=\langle c,d\rangle_a=0$.
Also $\kappa,\beta$ are odd and $\gamma$ is even.
The rows $B(c),B(\zeta),B(\omega),B(d)$ have determinant $\pm\Delta$
by elementary row operations. The first three are independent modulo
every prime, since at a prime dividing $\Delta$ they are
$Hb_0,b_0+b_1,b_2$ with $H\ne0$ in $\Fp$.

\smallskip
\noindent\emph{Choice of the rectangular blocks.}
To ensure integrality and control the linear equations modulo two,
choose $G\in\SL_s(\Z)$ such that
\begin{equation}\label{eq:choose-G}
 GE_0\equiv R\pmod{|H|},\qquad
 \im(\bar R)\subseteq\im(\bar G E_0).
\end{equation}
If $|H|>1$, the first condition admits a determinant-one completion by
Lemma~\ref{lin:reduction} since $\gcd(H,g)=1$. For the second condition,
extend a basis of $\im(\bar R)$ to a basis of a hyperplane in $\F_2^s$,
and then to a basis of $\F_2^s$. The resulting matrix has determinant
one. As $H$ is odd, the Chinese remainder theorem and
Lemma~\ref{lin:reduction} give the required lift modulo $2|H|$.
When $|H|=1$, only the condition modulo two is needed. Set $E=GE_0$
and $F=GF_0$.

\smallskip
\noindent\emph{Adjustment of the trace.}
We take $A_i=x_iI_r$ and $B_i=u_iI_s+d_iK$, where $K\in M_s(\Z)$
has trace zero. For a vector $\eta\in\Z^4$, put
\[
 x_i=\eta_i+sc_i,\qquad u_i=-\eta_i-rc_i.
\]
The equality $s-r=1$ gives $x_i+u_i=c_i$ and
$rx_i^2-su_i^2=rs c_i^2-\eta_i^2$. Since $\tr K=0$, the cross term in
$\tr(B_i^2)$ vanishes. The second condition in
\eqref{eq:two-constraints} therefore amounts to
\begin{equation}\label{eq:odd-trace}
 q_a(\eta)+\kappa\tr(K^2)=rsH-\nu.
\end{equation}
Let $b$ be the odd part of $|H\Delta|$, so $|H|\mid b$. Put
$m=rsH-\nu$. As $\kappa$ is odd, Lemma~\ref{arith:finite-congruence}
gives $\eta$ with $q_a(\eta)\equiv m\pmod{4b^2|\kappa|}$. Set
\[
 v=\frac{q_a(\eta)-m}{4b^2\kappa},\qquad
 K=G\bigl(bE_{1s}-2vbE_{s1}\bigr)G^{-1}.
\]
The matrix $bE_{1s}-2vbE_{s1}$ has square
$-2vb^2(E_{11}+E_{ss})$. Hence $\tr K=0$ and $\tr(K^2)=-4vb^2$,
as required by \eqref{eq:odd-trace}. The factor $b$ makes $K$ vanish
modulo $|H|$ and modulo every odd prime dividing $\Delta$. Since $b$
is odd, we also have
\begin{equation}\label{eq:K-two}
 \bar K=\bar G E_{1s}\bar G^{-1},\qquad
 \bar K^2=0,\qquad \bar K\bar E=0.
\end{equation}

\noindent\emph{The lower-left block.}
Define
\[
 D=\frac{R-E-K(\beta E+\gamma F)}{H},\qquad
 Z_i=c_iD+\zeta_iE+\omega_iF.
\]
By \eqref{eq:choose-G} and $K\equiv0\pmod{|H|}$, the matrix $D$
is integral. Since $x_i+u_i=c_i$, the pairings with $c$ and $d$ give
\[
 \sum_i a_i(Z_iA_i+B_iZ_i)
 =\sum_i a_i(c_iZ_i+d_iKZ_i)=HD+E+K(\beta E+\gamma F)=R.
\]
This verifies the first condition of \eqref{eq:two-constraints}.

\noindent\emph{The remaining linear equations.}
Set $(C,U,V,W)=\sum_i a_i(c_iY_i,\zeta_iY_i,\omega_iY_i,d_iY_i)$.
By \eqref{eq:block-map} we have
\begin{equation}\label{odd:linear-map}
 \cL(Y)=(CD+UE+VF,\ DC+EU+FV,\ C+WK).
\end{equation}
For each prime $p$, fix a triple $(P_1,S_1,Q_1)$ over $\Fp$ with
$\tr P_1=\tr S_1$. By Lemma~\ref{lin:smith} it suffices to show
that this triple lies in the image of \eqref{odd:linear-map}.

For odd $p$, set $C=Q_1$. Lemma~\ref{odd:moment} gives $U,V$ for
the equal-trace pair $(P_1-Q_1D,S_1-DQ_1)$. If $p\nmid\Delta$,
all four rows are independent, so we can realize these three
matrices with $W=0$. If $p\mid\Delta$, then $K=0$ modulo $p$,
so $W$ is immaterial and independence of the first three rows
suffices. In both cases we solve for the $Y_i$ entry by entry.

Now work over $\F_2$, omitting bars. By \eqref{eq:choose-G} we have
$R=EL$ for some $L\in M_r(\F_2)$. Hence $KR=0$ by \eqref{eq:K-two},
and $D=R+E$ since $H=\beta=1$, $\gamma=0$ and $KE=0$.
The parities in Lemma~\ref{lem:coefficients} give
$(C,U,V,W)=(Y_1,Y_1+Y_2,Y_3,Y_2)$. To obtain $Q_1$, take
$Y_1=Q_1+Y_2K$ and put $\widetilde Y=Y_2+LY_2K$. Then
\begin{align*}
 CD+UE+VF &=Q_1R+\widetilde Y E+Y_3F,\\
 DC+EU+FV &=RQ_1+E\widetilde Y+FY_3.
\end{align*}
Indeed, $\widetilde Y E=Y_2E$, $Y_2KR=0$ and $RY_2K=ELY_2K$.
Since $\tr(Q_1R)=\tr(RQ_1)$, Lemma~\ref{odd:moment} uniquely determines
$\widetilde Y,Y_3$ from $(P_1-Q_1R,S_1-RQ_1)$. The operator
$\mathcal T(Y)=LYK$ satisfies $\mathcal T^2=0$ because $K^2=0$.
Thus $(I+\mathcal T)^{-1}=I-\mathcal T$, which recovers $Y_2$
and then $Y_1$. Take $Y_4=0$. This proves surjectivity modulo
every prime and hence over $\Z$.
\end{proof}

\begin{proof}[Proof of Theorem~\ref{thm:main}]
Section~\ref{sec:reduction} gives the lower bound and reduces the
upper bound to \eqref{eq:normal}. Proposition~\ref{even:normalized-universality}
settles every even order. For odd order, apply
Lemma~\ref{odd:border-alternative}. In case \textup{(i)} use
Proposition~\ref{odd:full-border}. In case \textup{(ii)} the splitting
proved after the lemma gives a scalar block of order three and,
if $n>3$, a block of even order. Use Lemma~\ref{base:scalar-three}
and Proposition~\ref{even:normalized-universality} with the same
coefficients and take direct sums. Conjugating back gives the
desired representation in either case.
\end{proof}

\section{Residue rings and \texorpdfstring{$p$}{p}-adic integers}\label{sec:completion}

Hardikar and Garge~\cite[Theorems~3.1 and~3.2]{HardikarGarge2026}
consider diagonal forms over $\Z_p$ with at least three unit
coefficients. For $n=3$ they state a bound of four variables at
every prime. For $n\ge4$ their stated bounds are four at $p=2$
and three at odd primes. The integral theorem gives a uniform
bound of three, including in order two.

\begin{corollary}\label{cor:adic}
Let $n\ge2$ and let $R$ be either $\Z/m\Z$ with $m\ge2$ or $\Z_p$
with $p$ prime. For any $u_1,u_2,u_3\in R^\times$, the form
$u_1X_1^2+u_2X_2^2+u_3X_3^2$ is universal on $M_n(R)$.
If $R=\Z_2$ or $R=\Z/m\Z$ with $4\mid m$, no binary diagonal form
is universal on $M_n(R)$. In particular, three is the least number
of squares needed to represent every matrix in these cases.
\end{corollary}
\begin{proof}
\emph{Residue rings.}
Let $R=\Z/m\Z$. Choose positive representatives $b_i$ of $u_i$
successively, requiring $b_i\equiv1\pmod{\prod_{j<i}b_j}$ for
$i=2,3$. The Chinese remainder theorem applies because each earlier
representative is coprime to $m$. Hence $b_1,b_2,b_3,m$ are pairwise
coprime. For any $A\in M_n(R)$ choose an integral lift $\widetilde A$.
By Theorem~\ref{thm:main} there are integral matrices satisfying
\[
 \widetilde A=b_1X_1^2+b_2X_2^2+b_3X_3^2+mX_4^2.
\]
Reduction modulo $m$ gives the desired representation.

\emph{The $p$-adic integers.}
Fix $A\in M_n(\Z_p)$ and $u_1,u_2,u_3\in\Z_p^\times$. For $k\ge1$ let
\[
 F_k=\left\{(X_1,X_2,X_3)\in M_n(\Z_p)^3:
       \sum_{i=1}^3u_iX_i^2\equiv A\pmod{p^k}\right\}.
\]
Lifting the entries of a solution modulo $p^k$ shows that $F_k$
is nonempty. These sets are closed and nested in the compact space
$M_n(\Z_p)^3$. Any triple in their intersection represents $A$
exactly, since $\bigcap_{k\ge1}p^k\Z_p=\{0\}$.

\emph{Sharpness.}
Both $\Z_2$ and $\Z/m\Z$ with $4\mid m$ map onto $\Z/4\Z$.
Suppose $uX^2+vY^2$ is universal modulo four. If both coefficients
are even, the image modulo two is zero. If exactly one is odd,
the image modulo two consists of squares. The nilpotent Jordan block
$J_n$ over $\F_2$ is not a square. Indeed, $B^2=J_n$ would make
$B$ nilpotent, so $B^n=0$, whereas $B^{2n-2}=J_n^{n-1}\ne0$
and $2n-2\ge n$.

Thus $u,v$ are both odd. Multiplying by $u^{-1}$ modulo four
preserves universality and reduces the form to $X^2+Y^2$ or
$X^2-Y^2$. Applying Section~\ref{sec:lower} to integral lifts
excludes $I_n+2E_{11}$ in the first case and $2E_{11}$ in the second.
Taking $u_1=u_2=u_3=1$ proves the assertion about sums of squares.
\end{proof}

\begin{remark}
In particular, $\diag(3,1)$ is neither a square nor a sum of two
squares in $M_2(\Z_2)$. Indeed, it reduces to $I_2$ modulo two
and its trace is $0$ modulo four, whereas a sum of two squares
reducing to $I_2$ has trace $2$ modulo four. This gives a
counterexample to Corollary~2.2 of the first version of
\cite{HardikarGarge2026}.
\end{remark}

\section*{Use of generative AI}
A generative AI tool was used in a supporting role for editing the exposition, proofreading, LATEX preparation, and consistency checks of the arguments, calculations, and references. The authors take full responsibility for the content and correctness of this work.

\end{document}